\documentclass[12pt,reqno]{amsart}
\usepackage{amsmath,amsfonts,amsthm,color,amssymb, mathrsfs}

\usepackage{pxfonts}

\makeatletter
\@tfor\@tempa:=
\alpha \beta \gamma \delta \epsilon \zeta \eta \theta \iota \kappa \lambda \mu
\nu \xi \pi \rho \sigma \tau \upsilon \phi \chi \psi \omega \varepsilon
\vartheta \varpi \varrho \varsigma \varphi  
\do {
	\count255 \numexpr\@tempa+"7000\relax
	\expandafter\mathchardef\@tempa \count255 }
\makeatother

\usepackage{xcolor}
\usepackage[T1]{fontenc}
\usepackage{wasysym}
\usepackage[normalem]{ulem}
\usepackage{stmaryrd} 

\usepackage[left=1in, right=1in, top=1.1in,bottom=1.1in]{geometry}
\usepackage{enumitem}
\usepackage{hyperref}
\hypersetup{
	colorlinks   = true,
	citecolor    = blue,
	linkcolor=blue
}
\allowdisplaybreaks
\usepackage{csquotes}
\usepackage{graphicx}
\usepackage{pstricks}
\usepackage{lmodern}

\newtheorem{lemma}{Lemma}
\newtheorem{theorem}{Theorem}[section]

\newtheorem{definition}{Definition}
\newtheorem{example}{Example}

\newtheorem{thm}{Theorem}[section]

\newtheorem{lem}[thm]{Lemma}

\newtheorem{rem}[thm]{Remark}

\def \d{{\mathrm{d}}}

\newcommand{\E}{\mathbb{E}}

\newcommand{\bean}{\begin{eqnarray*}}
	\newcommand{\eean}{\end{eqnarray*}}

\newcounter{bean}
\newcommand{\benuma}{\setlength{\labelwidth}{.25in}
	
	\begin{list}
		{(\alph{bean})}{\usecounter{bean}}}
	\newcommand{\eenuma}{\end{list}}

\begin{document}
	
	\title[Does Euler discretization preserve most probable transition paths?]{Does Euler discretization preserve most probable transition paths?}
	\author[S. Liu]{Shanqi Liu}
	\address{School of Sciences, Great Bay University, Dongguan, Guangdong
		523000, China}
	\address{School of Mathematical Sciences, University of Science and Technology of China, Hefei, Anhui 230026, China}
	\email{shanqiliumath@126.com}
	
	\author[Q. Lian]{Qiqi Lian}
	\address{School of Sciences, Great Bay University, Dongguan, Guangzhou
		523000, China}
	\address{School of Mathematics, Sun Yat-sen University, Guangzhou, Guangdong 510275, China}
	\email{lianqq3@mail2.sysu.edu.cn}
	
	\author[J. Duan]{Jinqiao Duan}
	\address{School of Sciences, Great Bay University, Dongguan, Guangdong 523000, China}
	\email{duan@gbu.edu.cn}
	
	\author[H. Gao]{Hongjun Gao}
	\address{School of Mathematics, Southeast University, Nanjing, Jiangsu 211189, China}
	\email{hjgao@seu.edu.cn (Corresponding author)}

	\vspace{-2cm}
	\maketitle
	\vspace{-1cm}
	\begin{abstract}
		Whether numerical discretization preserves the most probable transition
		paths of stochastic dynamical systems is an important problem in stochastic dynamics.
		In this paper, we derive the Onsager--Machlup action functional for the Euler
		approximation of stochastic differential equations driven by additive Brownian noise.
		Our derivation is based on the Girsanov transformation and conditional exponential
		estimates under a class of norms on the path space.
		For fixed endpoints, we prove that the numerical action functionals $\Gamma$-converge to a functional with no divergence term. We also show that every sequence of numerical minimizers has a subsequence converging to a minimizer of the limiting functional.
		Finally, we derive the corresponding Euler--Lagrange equations.
		Numerical experiments illustrate that the most probable transition paths of
		the Euler approximation may converge to a path different from that of the
		original stochastic differential equation.
		
		\smallskip
		
	\end{abstract}


	\section{Introduction}
	Over the past few decades, the derivation of the Onsager-Machlup \cite{OM2,OM1} (OM) action functional for stochastic differential equations (SDEs) have developed rapidly, see, for example, \cite{Cap95,CD19,DB78,IW89,LG23,LZ99,MN02,SZ92}. And the most probable transition path theory based on Onsager-Machlup action functional has been widely applied in various research \cite{DLSV,PST,SHH,ZLW26}. One of the prime examples concerns SDEs of the form:
	\begin{align}\label{main equation}
		d X_t=V(X_t)d t+d B_t, X_0=x,
	\end{align}
	where $V=(V^i)_{1\leq i\leq d}: \mathbb{R}^{d}  \rightarrow \mathbb{R}^{d}$, $B_{t}=(B_t^i)_{1\leq i\leq d}$ is a $d$-dimensional Brownian motion under the given complete filtration probability
	space $(\Omega,\mathcal{F},(\mathcal{F}_t)_{t\ge0},\mathbb{P})$. According to classical theory \cite{Cap95, DB78, IW89}, it follows that for any reference path $\phi\in C^2([0,1], \mathbb{R}^d)$, 
	the OM functional for $X_t$ is defined by
	$$\lim_{\varepsilon\to 0}
	\frac{\mathbb{P}\big(\|X-\phi\|_{\infty} \leq \varepsilon\big)}
	{\mathbb{P}(\|B\|_{\infty}\leq\varepsilon)}
	=\exp{\{-\frac{1}{2}L(\phi,\dot{\phi})\}},$$
	and it can be written explicitly as
	$$L(\phi,\dot{\phi})=\int_{0}^{1}\left|\dot{\phi}_t-V(\phi_t)\right|^{2}d t+\int_{0}^{1} \operatorname{div}_{x}V(\phi_t)d t,$$	
	where $\operatorname{div}_{x}$ denotes the divergence operator with respect to the spatial variable $\phi_t\in\mathbb{R}^d$.
	In contrast to previous work associated with \eqref{main equation}, we are interested in Onsager-Machlup action functional of numerical approximations for the solution to equation \eqref{main equation}. 
	For simplicity of presentation, we consider uniform partitions
	of the interval $[0,1], t_i=\frac{i}{n},i=0,\cdots,n$. For every positive integer $n$, we
	define $\eta_n(t)=t_i$ when $t_i\leq t <t_i+\frac{1}{n}$. The dynamical behavior of the following Euler numerical approximation scheme shall be studied:
	\begin{align}\label{Euler-main equation}
		X^n_t=x+\int_{0}^{t}V(X^n_{\eta_n(s)})d s+B_t,
	\end{align}
	or
	\begin{align}\label{Euler-main equation-1}
		X^n_t=X^n_{t_k}+V(X^n_{t_k})(t-t_k)+B_t-B_{t_k},
	\end{align}
	for $t_k\leq t <t_{k+1}, k=0,\cdots,n-1$ and $X^n_0=x$.
	
	Note that, in numerical simulations of most probable transition paths, the plotted sample trajectories are typically generated by numerical schemes for the underlying SDEs rather than by the exact solution process itself. This observation naturally leads to the following question: Compared with the Onsager--Machlup action functional of the original solution process, would it be more reasonable and practically relevant to consider the Onsager--Machlup functional associated with the numerical solution?
	
	On the other hand, increasing attention has recently been devoted to the dynamical behaviors of numerical methods, which provide effective tools for exploring intrinsic properties of the exact solution; see, for example, \cite{CDH,CHJS1,CHJS2,DK23}. It is therefore natural to ask whether numerical schemes preserve the Onsager--Machlup action functional structure of the original SDEs.
	
	Motivated by the above considerations, in this paper we investigate the numerical Onsager--Machlup action functional associated with numerical approximations of stochastic differential equations. More precisely, for a given family of reference paths $(\phi^n)_{n\in\mathbb{N}}$, we derive the explicit expression of the numerical Onsager--Machlup functional corresponding to the Euler scheme as follows:
	$$\lim_{\varepsilon\to 0}
	\frac{\mathbb{P}\big(\|X^n-\phi^n\| \leq \varepsilon\big)}
	{\mathbb{P}(\|B\|\leq\varepsilon)}
	=\exp{\{-\frac{1}{2}L^n(\phi^n,\dot{\phi}^n)\}},$$
	where $L^n(\phi^n,\dot{\phi}^n)$ can be written explicitly as
	$$L^n(\phi^n,\dot{\phi}^n)=\int_{0}^{1}\left|\dot{\phi}^n_t-V(\phi^n_{\eta_n(t)})\right|^{2}d t.$$	
	
	As far as we know, this is the first work to derive the numerical Onsager-Machlup action functional for discretized SDEs. This fills a gap in the existing literature, where previous studies have mainly focused either on the continuous Onsager--Machlup functional itself or on other dynamical and convergence properties of numerical schemes, rather than on an explicit action functional associated with the discretized dynamics. We believe that, from both theoretical and numerical perspectives, the discrete Onsager--Machlup functional developed here may lead to a variety of interesting connections and applications in related areas. Moreover, 
	for fixed endpoints, we establish the \(\Gamma\)-convergence of the numerical action functionals and show that the limiting functional contains no divergence term. An \(O(n^{-1})\) error bound for the minimum values is obtained and the strong convergence of a subsequence of minimizers in the Cameron–Martin norm is proved.
	
	The remainder of this paper is organized as follows. In Section \ref{Preliminaries}, we recall some basic notations, assumptions
	and lemmas. And then our main result is stated and proved in Section \ref{main result}. In Section~\ref{sec:euler-variational}, we show that every sequence of Euler
	minimizers with fixed endpoints has a subsequence converging to a minimizer
	of the limiting functional.
	In Section~\ref{TMPP}, we derive the Euler--Lagrange equations for the
	numerical Onsager--Machlup action and compare the Euler minimizers and
	their limit with the most probable path of a one-dimensional diffusion.
	\section{Preliminaries and notation}\label{Preliminaries}   
	In this section, we recall some basic notations, assumptions and lemmas that will be used later. 
	\subsection{Notations and Assumptions}
	Throughoutthe paper we consider a fixed time interval $[0,1]$. To simplify the presentation we only deal with the uniform partition of this interval; that is, for each $n\geq1$ and $i= 0,1,\cdots,n$, we set $t_i=\frac{i}{n}$. We use C denotes a
	positive constant whose value may change from line to line. 
	
	In our paper, we let the norm $\|\cdot\|$ stands for a class of norms that dominate $L^2([0,1],\mathbb{R}^d)$ and satisfy the following assumption: 
	
	\textbf{(H1)} For every $1\leq i,j\leq d$ and every $c\in\mathbb{R},k\in0,\cdots,n$,
	$$\limsup_{\varepsilon\to 0}\E[\exp{\{cB^{i}_{{t_k}}B^{j}_{1}\}}|\|B\|\leq\varepsilon]\leq 1.$$
	
	\textbf{(H2)} Assume there exists constants $C_1,C_2>0, 0<q<p$ such that for all sufficiently small  $\varepsilon>0$: 
	$$\int_{0}^{1}|B_{\eta_n(t)}|^4d t\leq C_1\varepsilon^p,\quad\text{for almost $\omega\in\{\|B\|\leq \varepsilon\}$},$$
	and
	$$\mathbb{P}(\|B\|\leq \varepsilon)\geq \exp\{-\frac{C_2}{\varepsilon^q}\}.$$
	
	For each $n\geq1$, let $\phi^n$ be a reference path for the Euler scheme.
	We denote its value at time $t$ by $\phi^n_t$ and assume that
	$\phi^n_0=x$ and $\phi^n-x\in\mathcal H$.
	Cameron-Martin space $\mathcal{H}$ stands for  the class  of all absolutely continuous functions $h$
	such that $h(0) = 0$ and $\dot{h}\in L^2([0,1],\mathbb{R}^{d})$; the inner product is given by
	the formula
	$$(h_1, h_2)_{\mathcal{H}}:=\int_{0}^{1}\dot{h}_1(t)\dot{h}_2(t)\d t.$$

	\subsection{(Numerical) Onsager-Machlup action functional}
	Before we introduce the definition of numerical Onsager-Machlup action functional for numerical approximation of SDEs, we first recall the definition of Onsager-Machlup action functional for original SDEs. 
	\begin{definition}
		Let $\varepsilon>0$ be given. Consider a tube surrounding the reference path $\phi_t$, if for $\varepsilon$ sufficiently small we estimate the
		probability of the solution process $X_t$ of SDE \eqref{main equation}
		lying in this tube in the form:
		$$\mathbb{P}(\{\|X-\phi\|\leq\varepsilon\})\propto C(\varepsilon)\exp\Big\{-\frac{1}{2}\int_{0}^{T}\mathnormal{OM}(\phi_t, \dot{\phi}_t)d t \Big\},$$
		then integrand $\mathnormal{OM}(\phi_t,\dot{\phi}_t)$ is called $\text{\bf{Onsager-Machlup action function}}$ for
		SDEs. Where $\propto$ denotes the equivalence relation for $\varepsilon$ small enough and $\|\cdot\|$ is a suitable norm. We also call
		$\int_{0}^{1}\mathnormal{OM}(\phi_t, \dot{\phi}_t)d t$ the $\text{\bf{Onsager-Machlup action functional}}$ for 
		SDE.
	\end{definition}
	We now introduce the definition of Onsager-Machlup action functional for numerical approximation of SDEs.
	\begin{definition}
		For $n\geq1$, consider a tube of radius $\varepsilon$ around the reference path $\phi^n$. If for sufficiently small $\varepsilon>0$ we can express the
		probability of the numerical solution process $X^n_t$ of SDE \eqref{Euler-main equation}
		lying in this tube in the form:
		$$\mathbb{P}(\{\|X^n-\phi^n\|\leq\varepsilon\})\propto C(\varepsilon)\exp\Big\{-\frac{1}{2}\int_{0}^{T}\mathnormal{OM}^n(\phi^n_t, \dot{\phi}^n_t)d t \Big\},$$
		then integrand $\mathnormal{OM}^n(\phi^n_t,\dot{\phi}^n_t)$ is called   $\text{\bf{numerical Onsager-Machlup action function}}$ for
		SDEs. Where $\propto$ denotes the equivalence relation for $\varepsilon$ small enough and $\|\cdot\|$ is a suitable norm. We also call
		$\int_{0}^{1}\mathnormal{OM}^n(\phi^n_t, \dot{\phi}^n_t)d t$ the $\text{\bf{numerical Onsager-Machlup action functional}}$ for numerical solution process $X^n_t$ of SDE \eqref{Euler-main equation}.
	\end{definition}

	\subsection{Technical lemmas}
	Here we would put some technical lemmas that are frequently used. Lemma \ref{separate} is the most basic lemma while we derive Onsager-Machlup action
	functional for (numerical) SDEs. Lemma \ref{no random function} is used to deal with some conditional exponent moment associated with Wiener integral with the deterministic integrand functions.
	\begin{lemma}[\cite{IW89} \text{pp 536-537}]\label{separate}
		For a fixed $n\geqslant1$, let $I_1, \ldots, I_n $ be $n$ random variables defined on $(\Omega,\mathcal{F},\mathbb{P})$ and
		$\{A_\varepsilon;\varepsilon >0\}$ a family of sets in $\mathcal{F}$. Suppose that for any $c\in \mathbb{R}$ and any $i=1,\dots, n$, if we have
		\begin{align}
			\limsup _{\varepsilon \rightarrow 0} \E[\exp(cI_i)\vert A_\varepsilon]\leqslant 1.\nonumber
		\end{align}
		Then
		\begin{align}
			\lim_{\varepsilon\to 0} \E \left [\exp \left(\sum_{i=1}^{n}cI_i \right ) \bigg| A_\varepsilon \right ]= 1.\nonumber
		\end{align}
	\end{lemma}
	\begin{lemma}[\cite{SZ92}\label{no random function}]
		Let $f$ be a deterministic function in $L^2([0,1])$. Define $I_i(f):=\int_0^1f(t)dB^i_t$. If the norm $\|\cdot\|$ dominates the
		$L^1[0,1]$-norm then,
        $$\lim_{\varepsilon\to 0}
        \E\Big(\exp\Big(\int_{0}^{1}f(s)dB^i_s\Big)|\|B\|\leq\varepsilon\Big)=1,$$
		for all $f\in L^2([0,1]).$
	\end{lemma}
	\section{Main result and Proof}\label{main result}
	We now state our main result associated with numerical OM action functional for \eqref{Euler-main equation} or \eqref{Euler-main equation-1}.
	\begin{theorem}\label{main thm}
		Let $\|\cdot\|$ be a norm that dominates the $L^2([0,1],\mathbb R^d)$ norm and satisfies \textbf{(H1)} and \textbf{(H2)}.
		Assume that $V\in C_b^2(\mathbb R^d;\mathbb R^d)$.
		Let $X^n$ be the Euler approximation to \eqref{main equation} with $X^n_0=x$.
		For each $n\geq1$, let $\phi^n$ be a reference path with $\phi^n-x\in\mathcal H$.
		Then the OM action functional for $X^n$ exists and is given by
		\[
		L^n(\phi^n,\dot{\phi}^n)=\int_{0}^{1}\bigl|\dot{\phi}^n_t-V(\phi^n_{\eta_n(t)})\bigr|^2\,dt,
		\]
		or 
		\[
		L^n(\phi^n,\dot{\phi}^n)=\sum_{k=0}^{n-1}\int_{t_k}^{t_{k+1}}\bigl|\dot{\phi}^n_t-V(\phi^n_{t_{k}})\bigr|^2\,dt,
		\]
	\end{theorem}
	\begin{proof}
		Without loss of generality, we just prove $d=1$.
		Let
		\[
		Y_t^n=\phi^n_t+B_t,\qquad Y_0^n=x,
		\]
		and define
		\[
		u_t^n:=V(Y^n_{\eta_n(t)})-\dot{\phi}^n_t .
		\]
		Since \(V\in C_b^2(\mathbb{R})\) and \(\phi^n-x\in\mathcal H\), we have
		\[
		\mathbb E\exp\Big(\frac12\int_0^1|u_t^n|^2dt\Big)<\infty,
		\]
		hence the Novikov condition is satisfied. Therefore, by Girsanov theorem,
		\[
		\widehat B_t
		=
		B_t-\int_0^t u_s^n\,ds
		=
		B_t-\int_0^t\Big(V(Y^n_{\eta_n(s)})-\dot\phi^n_s\Big)ds
		\]
		is a one-dimensional Brownian motion under the probability measure
		\(\mathbb Q\) defined by
		\[
		\frac{d\mathbb Q}{d\mathbb P}=R^n,
		\]
		where
		\[
		R^n
		:=
		\exp\Big(
		\int_0^1 u_t^n\,dB_t
		-\frac12\int_0^1|u_t^n|^2dt
		\Big).
		\]
		Under \(\mathbb Q\), we have
		\[
		dY_t^n
		=
		\dot\phi^n_t\,dt+dB_t
		=
		V(Y^n_{\eta_n(t)})dt+d\widehat B_t,
		\]
		which is exactly the Euler scheme satisfied by \(X^n\). Hence the laws of
		\(Y^n\) under \(\mathbb Q\) and \(X^n\) under \(\mathbb P\) coincide.
		Consequently,
		\[
		\mathbb P(\|X^n-\phi^n\|\leq \varepsilon)
		=
		\mathbb Q(\|Y^n-\phi^n\|\leq \varepsilon).
		\]
		Since
		\[
		Y_t^n-\phi^n_t=B_t,
		\]
		we further obtain
		\[
		\mathbb{Q}(\|Y^n-\phi^n\|\leq\varepsilon)
		=\mathbb{Q}(\|B\|\leq\varepsilon).
		\]
		Therefore,
		\begin{align}\label{all}	
			\frac{\mathbb P(\|X^n-\phi^n\|\leq\varepsilon)}
			{\mathbb P(\|B\|\leq\varepsilon)}
			&=
			\frac{
				\mathbb Q(\|Y^n-\phi^n\|\leq\varepsilon)
			}{
				\mathbb P(\|B\|\leq\varepsilon)
			}
			\nonumber\\
			&=
			\frac{
				\mathbb E\Big(
				R^n\mathbb I_{\{\|B\|\leq\varepsilon\}}
				\Big)
			}{
				\mathbb P(\|B\|\leq\varepsilon)
			}
			\nonumber\\
			&=
			\mathbb E\Big(
			R^n\,\big|\, \|B\|\leq\varepsilon
			\Big)
			\nonumber\\
			&=
			\mathbb E\Bigg(
			\exp\Big(
			\int_0^1u_t^n\,dB_t
			-\frac12\int_0^1|u_t^n|^2dt
			\Big)
			\,\Big|\,\|B\|\leq\varepsilon
			\Bigg)\nonumber\\&= \mathbb{E}\Big(\exp\Big(\int_{0}^{1}\big(V(Y^n_{\eta_n(t)})-\dot{\phi}^n_t \big) d B_t-\frac{1}{2}\int_{0}^{1}\Big|V(Y^n_{\eta_n(t)})-\dot{\phi}^n_t\Big|^2d
			t\Big)|\|B\|\leq\varepsilon\Big)\nonumber\\&:=\exp\Big(-\frac{1}{2}\int_{0}^{1}\Big|V(\phi^n_{\eta_n(t)})-\dot{\phi}^n_t\Big|^2d
			t\Big)\mathbb{E}\Big(\exp(\sum_{i=1}^{4}\mathcal{I}^n_i)|\|B\|\leq\varepsilon\Big),
		\end{align}
		where
		\begin{align}
			\mathcal{I}^n_1&:=\int_{0}^{1} \big(V(Y^n_{\eta_n(t)})-V(\phi^n_{\eta_n(t)})\big)\dot\phi^n_t d t,\nonumber\\	
			\mathcal{I}^n_2&:=\frac{1}{2}\int_{0}^{1}\Big|V(\phi^n_{\eta_n(t)})\Big|^2 d t-\frac{1}{2}\int_{0}^{1}\Big|V(\phi^n_{\eta_n(t)}+B_{\eta_n(t)})\Big|^2 d t,\nonumber\\
			\mathcal{I}^n_3&:=\int_{0}^{1}-\dot{\phi}^n_t d B_t,\nonumber\\\mathcal{I}^n_4&=\int_{0}^{1}
			V(\phi^n_{\eta_n(t)}+B_{\eta_n(t)})d B_t.\nonumber
		\end{align}
		
		Firstly, we deal with the term $\mathcal{I}^n_1$. Since $\|B\|\leq\varepsilon$, by using the fact $V$ is Lipschitz continuous and bounded with constant $L$ and $\phi^n-x\in\mathcal H$, by H$\mathrm{\ddot{o}}$lder inequality  and \textbf{(H2)} we easily have 
		\begin{align*}
			|\mathcal{I}_1^n|
			&=\left|\int_0^1
				\big(V(Y^n_{\eta_n(t)})-V(\phi^n_{\eta_n(t)})\big)
				\dot\phi_t^n\,dt\right|\\
			&\leq C_L\int_0^1 |B_{\eta_n(t)}|\,|\dot\phi_t^n|\,dt\\
			&\leq C_L\left(\int_0^1 |B_{\eta_n(t)}|^2\,dt\right)^{1/2}
				\left(\int_0^1 |\dot\phi_t^n|^2\,dt\right)^{1/2}\\
			&\leq C_L\left(\int_0^1 |B_{\eta_n(t)}|^4\,dt\right)^{1/4}
				\|\dot\phi^n\|_{L^2}\\
			&\leq C_L C_1^{1/4}\|\dot\phi^n\|_{L^2}\varepsilon^{p/4}
			 \leq C\varepsilon^{p/4}.
		\end{align*}
So we easily get
		\begin{align}\label{I_1}
			\limsup _{\varepsilon \rightarrow 0}\ \E(\exp(c\mathcal{I}^n_{1})|\|B\|\leq\varepsilon)\leq1,
		\end{align}
		for  every real number $c$.
		
Similty to the term $\mathcal{I}^n_1$, for the term $\mathcal{I}^n_2$, we also have that
		\begin{align}\label{I_2}
			\limsup _{\varepsilon \rightarrow 0}\ \E(\exp(c\mathcal{I}^n_{2})|\|B\|\leq\varepsilon)\leq1,
		\end{align}
		for  every real number $c$.
		
		Note that $\phi^n-x\in\mathcal H$ and using Lemma \ref{no random function} we get
		\begin{align}\label{I_3}
			\limsup _{\varepsilon \rightarrow 0}\ \E(\exp(c\mathcal{I}^n_{3})|\|B\|\leq\varepsilon)\leq1,
		\end{align}
		for  every real number $c$.
		
		We now deal with the term $\mathcal{I}^n_4$. Applying classical Taylor expansion to $V(\phi^n_{\eta_n(t)}+B_{\eta_n(t)})$ at $\phi^n_{\eta_n(t)}$, we have that
		\begin{align}
			V(\phi^n_{\eta_n(t)}+B_{\eta_n(t)})=V(\phi^n_{\eta_n(t)})+V'(\phi^n_{\eta_n(t)})B_{\eta_n(t)}+R_t^{n},\nonumber
		\end{align}
		where $R_t^{n}$ denotes the Taylor-Lagrange's remainder term.
		
		We now rewrite $\mathcal{I}^n_4$.
		\begin{align}
			&\int_{0}^{1}
			V(\phi^n_{\eta_n(t)}+B_{\eta_n(t)})d B_t\nonumber\\
			&=\int_0^1V(\phi^n_{\eta_n(t)})d B_t+\int_{0}^{1}V'(\phi^n_{\eta_n(t)})B_{\eta_n(t)}dB_t+\int_0^1 R_t^ndB_t\nonumber\\&=\mathcal{I}^n_{41}+\mathcal{I}^n_{42}+\mathcal{I}^n_{43}.\nonumber
		\end{align}
		
		By Lemma $\ref{separate}$, we can deal with each term respectively. Since $V \in C_{b}^{2}\left(\mathbb{R} \right)$, by Lemma \ref{no random function} we have that
		\begin{align}\label{I_41}
			\limsup _{\varepsilon \rightarrow 0}\ \E(\exp(c\mathcal{I}^n_{41})|\|B\|\leq\varepsilon)\leq1,
		\end{align}
		for  every real number $c$.
		
		For the term $\mathcal{I}^n_{42}$, note that we can rewrite it as
		\begin{align*}
			\mathcal{I}_{42}^n
			&=\int_0^1 V'(\phi^n_{\eta_n(t)})B_{\eta_n(t)}\,dB_t\\
			&=\sum_{k=0}^{n-1}\int_{t_k}^{t_{k+1}}
			V'(\phi^n_{t_k})B_{t_k}\,dB_t\\
			&=\sum_{k=0}^{n-1}V'(\phi^n_{t_k})B_{t_k}
			(B_{t_{k+1}}-B_{t_k})\\
			&=V'(\phi^n_{t_{n-1}})B_{t_{n-1}}B_1\\
			&\quad+\sum_{k=0}^{n-2}
			V'(\phi^n_{t_k})B_{t_k}B_{t_{k+1}}
			-\sum_{k=0}^{n-1}V'(\phi^n_{t_k})B_{t_k}^2\\
			&:=\mathcal{I}_{421}^n+\mathcal{I}_{422}^n
			+\mathcal{I}_{423}^n.
		\end{align*}
		For the term $\mathcal{I}_{421}^n$, since
		$V'(\phi^n_{t_{n-1}})$ is deterministic and bounded, by \textbf{(H1)} we have
		\begin{align}\label{I_421}
			&\limsup_{\varepsilon\to0}
			\mathbb{E}\Big[
			\exp(c\mathcal{I}_{421}^n)
			\,\Big|\,\|B\|\leq\varepsilon\Big]\leq1,
		\end{align}
		for every real number $c$.
		
		For the terms $\mathcal{I}_{422}^n$ and $\mathcal{I}_{423}^n$,
		by \textbf{(H2)} and H\"older's inequality, on
		$\{\|B\|\leq\varepsilon\}$ we have
		\begin{align*}
			\sum_{k=0}^{n-1}|B_{t_k}|^2
			&\leq n^{1/2}
			\left(\sum_{k=0}^{n-1}|B_{t_k}|^4\right)^{1/2}\\
			&=n\left(\frac{1}{n}\sum_{k=0}^{n-1}|B_{t_k}|^4\right)^{1/2}\\
			&=n\left(\int_0^1|B_{\eta_n(t)}|^4dt\right)^{1/2}\\
			&\leq n\sqrt{C_1}\varepsilon^{p/2}.
		\end{align*}
		Using $2|ab|\leq a^2+b^2$ and the boundedness of $V'$,
		we have
		\begin{align*}
			&|\mathcal{I}_{422}^n|+|\mathcal{I}_{423}^n|\\
			&=\left|\sum_{k=0}^{n-2}
			V'(\phi^n_{t_k})B_{t_k}B_{t_{k+1}}\right|
			+\left|\sum_{k=0}^{n-1}
			V'(\phi^n_{t_k})B_{t_k}^2\right|\\
			&\leq C
			\sum_{k=0}^{n-2}|B_{t_k}|\,|B_{t_{k+1}}|
			+C\sum_{k=0}^{n-1}|B_{t_k}|^2\\
			&\leq C
			\sum_{k=0}^{n-2}
			\big(|B_{t_k}|^2+|B_{t_{k+1}}|^2\big)
			+C\sum_{k=0}^{n-1}|B_{t_k}|^2\\
			&\leq C
			\sum_{k=0}^{n-1}|B_{t_k}|^2\\
			&\leq nC\sqrt{C_1}
			\varepsilon^{p/2}.
		\end{align*}
		Consequently,
		\begin{align}\label{I_422}
			\lim_{\varepsilon\to0}
			\mathbb{E}\Big[
			\exp(c\mathcal{I}_{422}^n)
			\,\Big|\,\|B\|\leq\varepsilon\Big]=1,
		\end{align}
		and
		\begin{align}\label{I_423}
			\lim_{\varepsilon\to0}
			\mathbb{E}\Big[
			\exp(c\mathcal{I}_{423}^n)
			\,\Big|\,\|B\|\leq\varepsilon\Big]=1,
		\end{align}
		for every real number $c$.
		
		By \eqref{I_421}, \eqref{I_422}, \eqref{I_423}
		and Lemma~\ref{separate}, we have
		\begin{align}\label{I_42}
		\lim_{\varepsilon\to0}
		\mathbb{E}\Big[
		\exp(c\mathcal{I}_{42}^n)
		\,\Big|\,\|B\|\leq\varepsilon\Big]=1,
		\end{align}
			for every real number $c$. 
			
		Finally, it only remains to study the limit behavior of the term $\mathcal{I}^n_{43}$. For any $c\in \mathbb{R}$ and $\delta>0$ we can write
	
	For any $c\in\mathbb{R}$ and $\delta>0$, set $Z:=|c\mathcal I_{43}^n|$. Using the tail integral formula, we have
	\[
	\mathbb E\big(e^{Z}\mid \|B\|\leq\varepsilon\big)
	=1+\int_0^\infty e^\xi \mathbb P(Z>\xi\mid \|B\|\leq\varepsilon)\,d\xi.
	\]
	Splitting at $\delta$ gives that
	\begin{align}
		\mathbb E\big(e^{Z}\mid \|B\|\leq\varepsilon\big)
		&\le 1+\int_0^\delta e^\xi d\xi
		+\int_\delta^\infty e^\xi \mathbb P(Z>\xi\mid \|B\|\leq\varepsilon)\,d\xi \nonumber\\
		&\le e^\delta
		+\int_\delta^\infty e^\xi \mathbb P(Z>\xi\mid \|B\|\leq\varepsilon)\,d\xi.
		\nonumber
	\end{align}
	Moreover,
	\[
	\mathbb P(Z>\xi\mid \|B\|\leq\varepsilon)\le
	\mathbb P(Z>\delta\mid \|B\|\leq\varepsilon),\quad \xi\ge\delta,
	\]
	hence we obtain
	\[
	\mathbb E\big(e^{Z}\mid \|B\|\leq\varepsilon\big)
	\le
	e^\delta
	+
	\int_\delta^\infty e^\xi \mathbb P(Z>\xi\mid \|B\|\leq\varepsilon)\,d\xi
	+
	e^\delta \mathbb P(Z>\delta\mid \|B\|\leq\varepsilon).
	\]
		Recall that
		\begin{align}
			R_t^{n}&=V(\phi^n_{\eta_n(t)}+B_{\eta_n(t)})-V(\phi^n_{\eta_n(t)})-V'(\phi^n_{\eta_n(t)})B_{\eta_n(t)}\nonumber\\&=\int_0^1\Big(V'(\phi^n_{\eta_n(t)}+\theta B_{\eta_n(t)})-V'(\phi^n_{\eta_n(t)})\Big)d\theta\cdot B_{\eta_n(t)}.\nonumber
		\end{align}
		Define the martingale $M_t=c\int_{0}^{t}R_s^ndB_s$ whose quadratic variations can be estimated as follows,
		\begin{align}
			\langle M \rangle_t=c^2\int_{0}^{t}|R^n_s|^2ds\leq C\int_0^1|B_{\eta_n(t)}|^4d t\leq C_1\varepsilon^p,\nonumber
		\end{align}
		where assumption \textbf{(H2)} and the  Lipschitz continuity of $V'$ are used. Applying the exponential inequality for martingales, we have
		\begin{align}\label{exponential inequality for martingales1}
			\mathbb{P}\Big(\Big|c\int_{0}^{t}R^n_sdB_s\Big|>\xi, \|B\|\leq \varepsilon\Big)\leq \exp\Big(-\frac{\xi^2}{2C_1\varepsilon^{p}}\Big),
		\end{align}
		for every real number $c$.
		
		Using assumption \textbf{(H2)} again and inequality \eqref{exponential inequality for martingales1}, we have that
		\begin{align}
			&\mathbb{P}\Big(\Big|c\int_{0}^{1}R_s^ndB_s\Big|>\xi\Big|\|B\|\leq \varepsilon\Big)\nonumber\\&\leq \frac{\mathbb{P}\Big(\Big|c\int_{0}^{1}R_s^ndB_s\Big|>\xi,\|B\|\leq \varepsilon\Big)}{\mathbb{P}(\|B\|\leq\varepsilon)}\nonumber\\&\leq \exp\Big(-\frac{\xi^2}{2C_1\varepsilon^{p}}+C_2 \varepsilon^{-q}\big).\nonumber
		\end{align}
		Using the latter estimate we have for every $\delta>0$ and every $0<\varepsilon<1$
		\begin{align}
			\mathbb{E}&\Big(\exp(c\mathcal{I}^n_{43})|\|B\|\leq \varepsilon\Big)\nonumber \\&\leq e^{\delta}+\int_{\delta}^{\infty}\exp\Big\{\xi-\frac{\xi^2}{2C_1\varepsilon^{p}}+C_2 \varepsilon^{-q}\Big\}d \xi \nonumber\\&\quad+\exp\Big\{\delta-\frac{\delta^2}{2C_1\varepsilon^{p}}+C_2 \varepsilon^{-q}\Big\}.\nonumber
		\end{align}
		Letting $\varepsilon$ and then $\delta$ tend to zero, we obtain
		\begin{align}\label{I_{43}}
			\limsup _{\varepsilon \rightarrow 0}\ \mathbb{E}(\exp(c\mathcal{I}^n_{43})|\|B\|\leq\varepsilon)\leq1,
		\end{align}
		for every real number $c$.
		
		As a consequence, by \eqref{I_41}, \eqref{I_42}, \eqref{I_{43}} and Lemma $\ref{separate}$ we have
		\begin{align}\label{I_4}
			\limsup_{\varepsilon\to0}\ \E\big(\exp(c\mathcal I_4^n)\mid\|B\|\leq\varepsilon\big)\leq1,
		\end{align}
		for every real number $c$.
		
		Recall previous works \eqref{all}, \eqref{I_1}, \eqref{I_2}, \eqref{I_3}, \eqref{I_4} and then Lemma $\ref{separate}$ allows us to conclude that
		$$\lim _{\varepsilon \rightarrow 0} \frac{\mathbb{P}(\|X^n-\phi^n\|\leq\varepsilon)}{\mathbb{P}(\|B\|\leq\varepsilon)}=\exp \Big(-\frac{1}{2}
		\int_{0}^{1}|\dot{\phi}^n_t-V(\phi^n_{\eta_n(t)})|^{2} d t\Big).$$
		The proof of Theorem $\ref{main thm}$ is complete.
	\end{proof}
	\begin{rem}
		In contrast to the classical continuous Onsager-Machlup action functional associated with the diffusion process, our Euler-type discrete OM action functional
		\[
		L^n(\phi^n,\dot{\phi}^n)=\int_{0}^{1}\bigl|\dot{\phi}^n_t-V(\phi^n_{\eta_n(t)})\bigr|^2\,dt,
		\]
		does not contain any divergence correction term. The reason is closely related to the discrete structure of the Euler scheme. In the continuous setting, the drift varies continuously in time, and terms of the form
		\[
		\int_0^1 V'(\phi_t)B_t\,dB_t
		\]
		generate an additional quadratic variation contribution through Itô's formula, which eventually produces the divergence term in the Onsager-Machlup action functional.
		
		For the Euler approximation, however, the drift is frozen on each interval:
		\[
		V(\phi^n_{\eta_n(t)})
		=
		V(\phi^n_{t_k}),
		\qquad t\in[t_k,t_{k+1}).
		\]
		Consequently,
		\[
		\int_0^1
		V'(\phi^n_{\eta_n(t)})
		B_{\eta_n(t)}
		\,dB_t
		=
		\sum_{k=0}^{n-1}
		V'(\phi^n_{t_k})B_{t_k}
		(B_{t_{k+1}}-B_{t_k}),
		\]
		which is merely an Itô integral with piecewise constant adapted integrand. Since the integrand is frozen within each time interval, no additional quadratic variation correction appears, and hence the divergence term disappears at the discrete level.
	\end{rem}

	\section{Variational convergence of the Euler action functionals}\label{sec:euler-variational}

	In this section, we study the Euler action functionals and their minimizers as $n\to\infty$
	with both endpoints fixed. For $x,y\in\mathbb R^d$, set
	\[
	    \mathcal A_{x,y}
	    =\{\phi:\phi-x\in\mathcal H,\ \phi_1=y\}.
	\]
	For $\phi^n,\phi\in\mathcal A_{x,y}$, define
	\begin{equation}\label{eq:euler-actions}
	\begin{aligned}
	    \mathcal F_n(\phi^n)
	    &=L^n(\phi^n,\dot\phi^n)
	      =\int_0^1\big|\dot\phi^n_t-V(\phi^n_{\eta_n(t)})\big|^2\,dt,\\
	    \mathcal F(\phi)
	    &=\int_0^1\big|\dot\phi_t-V(\phi_t)\big|^2\,dt.
	\end{aligned}
	\end{equation}
	Here $L^n$ is the action functional in Theorem~\ref{main thm}.
	We write $\|\cdot\|_{L^2}$ for the norm in $L^2([0,1];\mathbb R^d)$.

	\begin{lem}\label{lem:euler-consistency}
	For every $n\ge1$ and $\phi^n,\phi\in\mathcal A_{x,y}$, we have
	\begin{equation}\label{eq:euler-coercive}
	\begin{aligned}
	    \|\dot\phi^n\|_{L^2}^2&\le 2\mathcal F_n(\phi^n)+2\|V\|_\infty^2,\\
	    \|\dot\phi\|_{L^2}^2&\le 2\mathcal F(\phi)+2\|V\|_\infty^2.
	\end{aligned}
	\end{equation}
	For every $R>0$, there exists a constant $C_R$ independent of $n$ and $\phi^n$
	such that
	\begin{equation}\label{eq:euler-consistency}
	    |\mathcal F_n(\phi^n)-\mathcal F(\phi^n)|\le \frac{C_R}{n}
	    \qquad\text{whenever }\|\dot\phi^n\|_{L^2}\le R.
	\end{equation}
	\end{lem}
	\begin{proof}
	By $|a+b|^2\le 2|a|^2+2|b|^2$, we have
	\begin{align*}
	    \|\dot\phi^n\|_{L^2}^2
	    &\le 2\int_0^1|\dot\phi^n_t-V(\phi^n_{\eta_n(t)})|^2\,dt
	        +2\int_0^1|V(\phi^n_{\eta_n(t)})|^2\,dt\\
	    &\le 2\mathcal F_n(\phi^n)+2\|V\|_\infty^2.
	\end{align*}
	Replacing $\eta_n(t)$ by $t$ and $\phi^n$ by $\phi$ gives the second inequality in \eqref{eq:euler-coercive}.

	For $t_k\le t\le t_{k+1}$, by the Cauchy--Schwarz inequality we have
	\begin{align}\label{esti of phi}
	    |\phi^n_t-\phi^n_{t_k}|^2
	    &=\left|\int_{t_k}^t\dot\phi^n_s\,ds\right|^2\nonumber\\
	    &\le (t-t_k)\int_{t_k}^t|\dot\phi^n_s|^2\,ds
	     \le (t-t_k)\int_{t_k}^{t_{k+1}}|\dot\phi^n_s|^2\,ds,
	\end{align}
	so we have
	\begin{equation}\label{eq:euler-drift-error}
	\begin{aligned}
	    &\int_0^1|V(\phi^n_{\eta_n(t)})-V(\phi^n_t)|^2\,dt\\
	    &\quad\le C_L\sum_{k=0}^{n-1}\int_{t_k}^{t_{k+1}}
	                |\phi^n_t-\phi^n_{t_k}|^2\,dt\\
	    &\quad\le C_L\sum_{k=0}^{n-1}
	        \left(\int_{t_k}^{t_{k+1}}(t-t_k)\,dt\right)
	        \left(\int_{t_k}^{t_{k+1}}|\dot\phi^n_s|^2\,ds\right)\\
	    &\quad= \frac{C_L}{2}\sum_{k=0}^{n-1}(t_{k+1}-t_k)^2
	        \int_{t_k}^{t_{k+1}}|\dot\phi^n_s|^2\,ds\\
	    &\quad= \frac{C_L}{2n^2}\sum_{k=0}^{n-1}
	        \int_{t_k}^{t_{k+1}}|\dot\phi^n_s|^2\,ds
	     =\frac{C_L}{2n^2}\|\dot\phi^n\|_{L^2}^2.
	\end{aligned}
	\end{equation}
	Using $\big||a|^2-|b|^2\big|\le |a-b|(|a|+|b|)$ and
	\eqref{eq:euler-drift-error}, we have
	\begin{align*}
	    &|\mathcal F_n(\phi^n)-\mathcal F(\phi^n)|\\
	    &\quad\le 2\int_0^1|V(\phi^n_{\eta_n(t)})-V(\phi^n_t)|
	                 \big(|\dot\phi^n_t|+\|V\|_\infty\big)\,dt\\
	    &\quad\le 2\left(\int_0^1|V(\phi^n_{\eta_n(t)})-V(\phi^n_t)|^2\,dt\right)^{1/2}
	              \big(\|\dot\phi^n\|_{L^2}+\|V\|_\infty\big)\\
	    &\quad\le \frac{\sqrt{2C_L}}{n}\|\dot\phi^n\|_{L^2}
	              \big(\|\dot\phi^n\|_{L^2}+\|V\|_\infty\big)
	     \le \frac{\sqrt{2C_L}\,R(R+\|V\|_\infty)}{n}.
	\end{align*}
	So \eqref{eq:euler-consistency} is proved.
	\end{proof}

	For each fixed $\phi\in\mathcal A_{x,y}$, taking $\phi^n=\phi$ in
	\eqref{eq:euler-consistency} gives
	\begin{equation}\label{eq:euler-pointwise-limit}
	    \lim_{n\to\infty}\mathcal F_n(\phi)
	    =\mathcal F(\phi)
	    =\int_0^1|\dot\phi_t-V(\phi_t)|^2\,dt.
	\end{equation}
	For the variational convergence result below, we extend both functionals
	to $C([0,1];\mathbb R^d)$ by setting $\mathcal F_n(\phi)=\mathcal F(\phi)=+\infty$
	for $\phi\notin\mathcal A_{x,y}$.

	\begin{thm}\label{thm:euler-minimizers}
	For the functionals defined in \eqref{eq:euler-actions}, the following assertions hold.
	\begin{enumerate}[label=\textup{(\roman*)},leftmargin=2.2em,
	                  topsep=3pt,itemsep=4pt,parsep=0pt]
	\item The functionals $\mathcal F_n$ and $\mathcal F$ attain their minima
	on $\mathcal A_{x,y}$ for every $n\ge1$.

	\item The sequence $(\mathcal F_n)$ $\Gamma$-converges to $\mathcal F$
	with respect to the uniform norm on $C([0,1];\mathbb R^d)$.
	Moreover, there exists a constant $C>0$, independent of $n$, such that
	\begin{equation}\label{eq:euler-minimum-error}
	    \left|\min_{\phi^n\in\mathcal A_{x,y}}\mathcal F_n(\phi^n)
	          -\min_{\phi\in\mathcal A_{x,y}}\mathcal F(\phi)\right|
	    \le \frac{C}{n}.
	\end{equation}

	\item For each $n\ge1$, let $\phi^n$ be any minimizer of $\mathcal F_n$
	on $\mathcal A_{x,y}$. Then there exist a subsequence $(\phi^{n_j})$
	and a minimizer $\psi$ of $\mathcal F$ on $\mathcal A_{x,y}$ such that
	\[
	    \lim_{j\to\infty}\|\phi^{n_j}-\psi\|_{\mathcal H}=0.
	\]
	If $\mathcal F$ has a unique minimizer, the whole sequence $(\phi^n)$
	converges to it in $\mathcal H$.
	\end{enumerate}
	\end{thm}
	\begin{proof}
	\noindent\textbf{STEP 1. Existence of minimizers.}
	In this step, we shall prove that $\mathcal F_n$ and $\mathcal F$ attain their
	minima on $\mathcal A_{x,y}$. Since the path $\phi_t=x+t(y-x)$ belongs to
	$\mathcal A_{x,y}$ and satisfies $\dot\phi_t=y-x$, so we have
	\begin{equation}\label{eq:euler-infima}
	\begin{aligned}
	    0\le\inf_{\eta\in\mathcal A_{x,y}}\mathcal F_n(\eta)
	    &\le \int_0^1\big|y-x-V(x+\eta_n(t)(y-x))\big|^2\,dt\\
	    &\le \big(|y-x|+\|V\|_\infty\big)^2<\infty,\\
	    0\le\inf_{\eta\in\mathcal A_{x,y}}\mathcal F(\eta)
	    &\le \int_0^1\big|y-x-V(x+t(y-x))\big|^2\,dt\\
	    &\le \big(|y-x|+\|V\|_\infty\big)^2<\infty.
	\end{aligned}
	\end{equation}
	Fix $n$ and let $(\phi^m)_{m\ge1}\subset\mathcal A_{x,y}$ be a minimizing sequence for
	$\mathcal F_n$, that is,
	\begin{align}\label{minimizing sequence}
		\lim_{m\to\infty}\mathcal F_n(\phi^m)
		=\inf_{\eta\in\mathcal A_{x,y}}\mathcal F_n(\eta).
	\end{align}
	Since the infimum is finite, \eqref{minimizing sequence} implies that
	$(\mathcal F_n(\phi^m))$ is bounded. Hence \eqref{eq:euler-coercive} gives
	\begin{equation}\label{eq:euler-seq-derivative}
	    \sup_m\|\dot\phi^m\|_{L^2}^2
	    \le 2\sup_m\mathcal F_n(\phi^m)+2\|V\|_\infty^2<\infty.
	\end{equation}
	For $0\le s<t\le1$, applying the Cauchy--Schwarz inequality
	as in \eqref{esti of phi}, we have
	\begin{equation}\label{eq:euler-seq-increments}
	    |\phi^m_t-\phi^m_s|
	     \le (t-s)^{1/2}\|\dot\phi^m\|_{L^2}.
	\end{equation}
	Taking $s=0$ and using $\phi^m_0=x$, we have
	\begin{equation}\label{eq:euler-seq-uniform}
	    \|\phi^m\|_\infty
	    \le |x|+\sup_{0\le t\le1}|\phi^m_t-x|
	    \le |x|+\|\dot\phi^m\|_{L^2}.
	\end{equation}
	It follows from \eqref{eq:euler-seq-derivative}, \eqref{eq:euler-seq-increments}
	and \eqref{eq:euler-seq-uniform} that $(\phi^m)$ is uniformly bounded and equicontinuous.
	By the Arzel\`a--Ascoli theorem and weak compactness in $L^2$,
	we can therefore choose a subsequence, still denoted by $(\phi^m)$, such that
	\begin{align}\label{ephi-1}
		\|\phi^m-\phi^n\|_\infty\longrightarrow0,
	\end{align}
	and
	\begin{align}\label{ephi-2}
		\dot\phi^m\rightharpoonup g\quad\text{in }L^2,
	\end{align}
	where $g\in L^2$.
	For each $t\in[0,1]$, \eqref{ephi-1} gives $\int_0^t\dot\phi^m_s\,ds=\phi^m_t-x\to\phi^n_t-x$.
	By \eqref{ephi-2}, the integral $\int_0^t\dot\phi^m_s\,ds$ also converges to $\int_0^t g_s\,ds$.
	Hence $\phi^n_t=x+\int_0^t g_s\,ds$ and $\dot\phi^n=g$ almost everywhere, so $\phi^n\in\mathcal A_{x,y}$.
	
	By \eqref{ephi-2}, $\dot\phi^m\rightharpoonup\dot\phi^n$ in $L^2$.
	By the weak lower semicontinuity of the $L^2$ norm,  the triangle inequality
	and the Lipschitz continuity of $V$, we have
	\begin{equation}\label{eq:euler-norm-estimate}
	\begin{aligned}
	    \inf_{\eta\in\mathcal A_{x,y}}\mathcal F_n(\eta)
	    &\le \mathcal F_n(\phi^n)
	     =\|\dot\phi^n-V(\phi^n_{\eta_n(\cdot)})\|_{L^2}^2\\
	    &\le\liminf_{m\to\infty}
	        \|\dot\phi^m-V(\phi^n_{\eta_n(\cdot)})\|_{L^2}^2\\
	    &\le\liminf_{m\to\infty}
	        \Big(\sqrt{\mathcal F_n(\phi^m)}
	        +\|V(\phi^m_{\eta_n(\cdot)})-V(\phi^n_{\eta_n(\cdot)})\|_{L^2}\Big)^2\\
	    &\le\liminf_{m\to\infty}
	        \Big(\sqrt{\mathcal F_n(\phi^m)}
	        +\sqrt{C_L}\,\|\phi^m-\phi^n\|_\infty\Big)^2\\
	    &=\lim_{m\to\infty}\mathcal F_n(\phi^m)
	     =\inf_{\eta\in\mathcal A_{x,y}}\mathcal F_n(\eta),
	\end{aligned}
	\end{equation}
	where \eqref{minimizing sequence} and \eqref{ephi-1} are used. Thus $\phi^n$ minimizes $\mathcal F_n$ on $\mathcal A_{x,y}$.
	Replacing $\eta_n(t)$ by $t$ gives a minimizer of $\mathcal F$.

	\noindent\textbf{STEP 2. Variational limit and convergence of the minimum values.}
	To prove the $\Gamma$-liminf inequality, we first establish the lower
	semicontinuity of $\mathcal F$ with respect to the uniform norm.
	More precisely, we claim that for every sequence $(\phi^m)$ in
	$C([0,1];\mathbb R^d)$,
	\begin{equation}\label{eq:euler-lsc}
	    \|\phi^m-\phi\|_\infty\longrightarrow0
	    \quad\Longrightarrow\quad
	    \mathcal F(\phi)\le\liminf_{m\to\infty}\mathcal F(\phi^m).
	\end{equation}
	Indeed, let $\phi^m\to\phi$ uniformly. If the lower limit is infinite,
	\eqref{eq:euler-lsc} is immediate. Otherwise, choose a subsequence
	$(\phi^{m_j})\subset\mathcal A_{x,y}$ such that
	\[
	    \lim_{j\to\infty}\mathcal F(\phi^{m_j})
	    =\liminf_{m\to\infty}\mathcal F(\phi^m)<\infty.
	\]
	By \eqref{eq:euler-coercive}, $\sup_j\|\dot\phi^{m_j}\|_{L^2}<\infty$.
	By weak compactness, we can choose a further subsequence such that
	$\dot\phi^{m_j}\rightharpoonup g$ in $L^2$.
	Since $\phi^{m_j}\to\phi$ uniformly, the argument following \eqref{ephi-2}
	gives $\phi\in\mathcal A_{x,y}$ and $\dot\phi=g$ almost everywhere.
	As in \eqref{eq:euler-norm-estimate}, with $\eta_n(t)$ replaced by $t$, we obtain
	\[
	\begin{aligned}
	    \mathcal F(\phi)
	    &\le\liminf_{j\to\infty}
	        \Big(\sqrt{\mathcal F(\phi^{m_j})}
	        +\sqrt{C_L}\,\|\phi^{m_j}-\phi\|_\infty\Big)^2\\
	    &=\lim_{j\to\infty}\mathcal F(\phi^{m_j})
	     =\liminf_{m\to\infty}\mathcal F(\phi^m).
	\end{aligned}
	\]

	We now prove the $\Gamma$-liminf inequality for $(\mathcal F_n)$.
	Let $(\phi^n)$ be any sequence in $C([0,1];\mathbb R^d)$ such that
	$\|\phi^n-\phi\|_\infty\to0$. It suffices to consider the case
	$\liminf_{n\to\infty}\mathcal F_n(\phi^n)<\infty$.
	Choose a subsequence $(\phi^{n_j})\subset\mathcal A_{x,y}$
	such that $\mathcal F_{n_j}(\phi^{n_j})\to
	\liminf_{n\to\infty}\mathcal F_n(\phi^n)$.
		By \eqref{eq:euler-coercive}, we have $\sup_j\|\dot\phi^{n_j}\|_{L^2}<\infty$. We can therefore apply
	\eqref{eq:euler-consistency} with the same $R>0$ for all $j$ to get
	\[
	    \sup_j\|\dot\phi^{n_j}\|_{L^2}\le R,\qquad
	    |\mathcal F_{n_j}(\phi^{n_j})-\mathcal F(\phi^{n_j})|
	    \le \frac{C_R}{n_j}\longrightarrow0,
	\]
	as $j\to\infty$. Hence, by \eqref{eq:euler-lsc}, we have
	\[
	    \mathcal F(\phi)
	    \le\liminf_{j\to\infty}\mathcal F(\phi^{n_j})
	    =\lim_{j\to\infty}\mathcal F_{n_j}(\phi^{n_j})
	    =\liminf_{n\to\infty}\mathcal F_n(\phi^n).
	\]
	To prove the $\Gamma$-limsup inequality, fix $\phi\in C([0,1];\mathbb R^d)$
	and take $\phi^n=\phi$ for every $n\ge1$. Then $\|\phi^n-\phi\|_\infty=0$.
	By \eqref{eq:euler-pointwise-limit} and our convention outside $\mathcal A_{x,y}$, we have
	\[
	\begin{aligned}
	    \limsup_{n\to\infty}\mathcal F_n(\phi^n)
	    &=\lim_{n\to\infty}\mathcal F_n(\phi^n)\\
	    &=\begin{cases}
	        \displaystyle\int_0^1|\dot\phi_t-V(\phi_t)|^2\,dt,
	            &\phi\in\mathcal A_{x,y},\\[1ex]
	        +\infty,&\phi\notin\mathcal A_{x,y}
	    \end{cases}\\
	    &=\mathcal F(\phi).
	\end{aligned}
	\]
	Together with the lower bound, $\Gamma$-convergence is proved.

	To prove \eqref{eq:euler-minimum-error}, we now take $\phi^n$ to be any
	minimizer of $\mathcal F_n$ and $\psi$ to be any minimizer of $\mathcal F$.
	By \eqref{eq:euler-coercive} and \eqref{eq:euler-infima}, we have
	\[
	\begin{aligned}
	    \max\{\|\dot\phi^n\|_{L^2}^2,\|\dot\psi\|_{L^2}^2\}
	    &\le 2\max\{\mathcal F_n(\phi^n),\mathcal F(\psi)\}
	        +2\|V\|_\infty^2\\
	    &\le 2\big(|y-x|+\|V\|_\infty\big)^2+2\|V\|_\infty^2.
	\end{aligned}
	\]
	Applying
	\eqref{eq:euler-consistency} to both $\phi^n$ and $\psi$ with the same $R$, and using $\mathcal F_n(\phi^n)\leq\mathcal F_n(\psi)$
	and $\mathcal F(\psi)\leq\mathcal F(\phi^n)$, we have
	\begin{align*}
	    \mathcal F(\psi)-\frac{C_R}{n}
	    &\le \mathcal F(\phi^n)-\frac{C_R}{n}
	     \le \mathcal F_n(\phi^n)\\
	    &\le \mathcal F_n(\psi)
	     \le \mathcal F(\psi)+\frac{C_R}{n}.
	\end{align*}
	So \eqref{eq:euler-minimum-error} is proved.

	\noindent\textbf{STEP 3. Convergence of the minimizers.}

	In this step, we shall prove that there exists a subsequence of $(\phi^n)$ converging
	strongly in $\mathcal H$ to a minimizer of $\mathcal F$.
	And if $\psi$ is the unique minimizer of $\mathcal F$, we shall also show that
	the sequence $(\phi^n)$ converges strongly to $\psi$ in $\mathcal H$.

	Since $\mathcal F(\psi)\leq\mathcal F(\phi^n)$ and
	$\mathcal F_n(\phi^n)\leq\mathcal F_n(\psi)$, by \eqref{eq:euler-consistency} we have
	\begin{equation}\label{eq:euler-near-minimum}
	    0\leq\mathcal F(\phi^n)-\mathcal F(\psi)
	    \leq\mathcal F_n(\phi^n)-\mathcal F_n(\psi)+\frac{2C_R}{n}
	    \leq\frac{2C_R}{n}\longrightarrow0.
	\end{equation}
	Combining \eqref{eq:euler-coercive} with \eqref{eq:euler-near-minimum}, we have
	\[
	    \sup_{n\geq1}\|\dot\phi^n\|_{L^2}^2
	    \leq 2\sup_{n\geq1}\mathcal F(\phi^n)+2\|V\|_\infty^2
	    \leq 2\mathcal F(\psi)+4C_R+2\|V\|_\infty^2<\infty.
	\]
	Consider any subsequence of $(\phi^n)$. As in
	\eqref{eq:euler-seq-increments}--\eqref{ephi-2}, we can choose a further
	subsequence $(\phi^{n_j})$ and a path $\psi_*\in\mathcal A_{x,y}$ such that
	\[
	    \|\phi^{n_j}-\psi_*\|_\infty\longrightarrow0,\qquad
	    \dot\phi^{n_j}\rightharpoonup\dot\psi_*
	    \quad\text{in }L^2.
	\]
	By \eqref{eq:euler-lsc} and \eqref{eq:euler-near-minimum}, we have
	\[
	    \mathcal F(\psi)=\min_{\eta\in\mathcal A_{x,y}}\mathcal F(\eta)
	    \leq\mathcal F(\psi_*)
	    \leq\liminf_{j\to\infty}\mathcal F(\phi^{n_j})
	    =\mathcal F(\psi).
	\]
	Thus $\psi_*$ minimizes $\mathcal F$ on $\mathcal A_{x,y}$ and
	$\mathcal F(\phi^{n_j})\to\mathcal F(\psi_*)$.

	We now start to prove that
	\[
	\lim_{j\to\infty}
	\|\phi^{n_j}-\psi_*\|_{\mathcal H}=0.
	\]
	To this end, by \eqref{eq:euler-actions}, the reverse
	triangle inequality and the Lipschitz continuity of $V$,
	we have
	\[
	\begin{aligned}
	    \left|\|\dot\phi^{n_j}-V(\psi_*)\|_{L^2}
	          -\sqrt{\mathcal F(\phi^{n_j})}\right|
	    &\leq\|V(\phi^{n_j})-V(\psi_*)\|_{L^2}\\
	    &\leq\sqrt{C_L}\,\|\phi^{n_j}-\psi_*\|_\infty
	      \longrightarrow0.
	\end{aligned}
	\]
	Hence $\|\dot\phi^{n_j}-V(\psi_*)\|_{L^2}^2\to\mathcal F(\psi_*)$.
	Moreover, $\dot\phi^{n_j}\rightharpoonup\dot\psi_*$ in $L^2$ implies
	\[
	    \langle\dot\phi^{n_j}-\dot\psi_*,\dot\psi_*-V(\psi_*)\rangle_{L^2}
	    \longrightarrow0.
	\]
	Consequently, we have
	\[
	\begin{aligned}
	    \|\phi^{n_j}-\psi_*\|_{\mathcal H}^2
	    &=\|\dot\phi^{n_j}-\dot\psi_*\|_{L^2}^2\\
	    &=\|\dot\phi^{n_j}-V(\psi_*)\|_{L^2}^2-\mathcal F(\psi_*)\\
	    &\quad-2\langle\dot\phi^{n_j}-\dot\psi_*,
	                   \dot\psi_*-V(\psi_*)\rangle_{L^2}\longrightarrow0.
	\end{aligned}
	\]

	Finally, assume that $\psi$ is the unique minimizer of $\mathcal F$
	on $\mathcal A_{x,y}$. Then $\psi_*=\psi$.
	Thus every subsequence of $(\phi^n)$ has a further subsequence
	converging strongly to $\psi$ in $\mathcal H$. It follows that
	\[
	    \lim_{n\to\infty}\|\phi^n-\psi\|_{\mathcal H}=0.
	\]
	\end{proof}

	\section{Most probable paths and numerical experiments}\label{TMPP}
	In this section, we first derive the Euler--Lagrange equations for the numerical
	Onsager--Machlup action functional. And then we compare the minimizers of numerical OM functional and
	their limit with the most probable path of a one-dimensional diffusion.
	
	Recall that the most probable path $\phi^n$ is the minimiser of the numerical Onsager-Machlup action functional $L^n$ we have derived in Theorem \ref{main thm}
	\begin{align*}
		L^n(\phi^n,\dot{\phi}^n)
		=\sum_{k=0}^{n-1}
		\int_{t_k}^{t_{k+1}}
		\left|\dot{\phi}^n_t-V(\phi^n_{t_k})\right|^2dt,
		\quad t_k=\frac{k}{n},
	\end{align*}
	hence, by the calculus of variations, the path $\phi^n$ satisfies
	$$
    \delta L^n=0.
    $$
	Take a variation
	\begin{align*}
	\phi^{\theta, n}_t
	=\phi^n_t+\theta h^n_t,\qquad h^n_0=h^n_1=0.
    \end{align*}
	Then
	\begin{align*}
	\frac{d}{d\theta}L^n(\phi^{\theta, n})\Big|_{\theta=0}
	=2\sum_{k=0}^{n-1}
	\int_{t_k}^{t_{k+1}}
	\left(\dot{\phi}^n_t-V(\phi^n_{t_k})\right)
	\cdot\left(\dot{h}^n_t-DV(\phi^n_{t_k})h^n_{t_k}\right)dt.
    \end{align*}
	Integrating by parts on each interval $(t_k,t_{k+1})$,
	we obtain
	\begin{align}
	\delta L^n&=2\sum_{k=0}^{n-1}
	\Big[\big(\dot{\phi}^n_t-V(\phi^n_{t_k})\big)\cdot h^n_t\Big]_{t_k}^{t_{k+1}}
	-2\sum_{k=0}^{n-1}
	\int_{t_k}^{t_{k+1}}
    \ddot{\phi}^n_t\cdot h^n_tdt\nonumber\\&\quad-2\sum_{k=0}^{n-1}
	\int_{t_k}^{t_{k+1}}
	\left(\dot{\phi}^n_t-V(\phi^n_{t_k})\right)
	\cdot DV(\phi^n_{t_k})h^n_{t_k}dt.\nonumber
	\end{align}
	Since the variation $h^n$ is arbitrary in $C_c^\infty((t_k,t_{k+1}))$,
	the fundamental lemma of the calculus of variations yields
	\begin{align*}
	\ddot{\phi}^n_t=0
	\quad \text{in the weak sense on }(t_k,t_{k+1}).
    \end{align*}
	Hence the minimizer is affine on every subinterval.
	
	At each interior node $t_k$, the boundary terms yield the jump condition
	\begin{align*}
	\dot{\phi}^n(t_k^+)-\dot{\phi}^n(t_k^-)
	=V(\phi^n_{t_k})-V(\phi^n_{t_{k-1}})-DV(\phi^n_{t_k})^\top
	\int_{t_k}^{t_{k+1}}
	\left(\dot{\phi}^n_t-V(\phi^n_{t_k})\right)dt.
	\end{align*}
	
	Therefore, the Euler-Lagrange system associated with the numerical
	OM functional is given by
	\begin{align}\label{EL}
		\begin{cases}
			\ddot{\phi}^n_t=0, & t\in (t_k,t_{k+1}), \\[1ex]
			\dot{\phi}^n(t_k^+)-\dot{\phi}^n(t_k^-)
			=
			V(\phi^n_{t_k})-V(\phi^n_{t_{k-1}})
			-DV(\phi^n_{t_k})^\top I_k,
			& k=1,\dots,n-1,
		\end{cases}
	\end{align}
	where 
	\[
	I_k := \int_{t_k}^{t_{k+1}}
	\big(\dot{\phi}^n_t - V(\phi^n_{t_k})\big)\,dt.
	\]
	Now we apply our results to the following example.
	\begin{example}
	Consider the following scalar Euler numerical approximation scheme on the interval $[0,1]$ with the uniform partitions $t_k=\frac{k}{n}, k=0,1,\dots,n$,
	\begin{align}\label{example}
	X^n_t=-1+\int_{0}^{t}
	\sin(\pi X^n_{\eta_n(s)})d s+B_t, 
	\quad \eta_n(t)=t_i \,\text{ if }\, t_i\leq t <t_i+\frac{1}{n},
	\end{align}
	or, equivalently,
    \begin{align*}
	X^n_t=X^n_{t_k}+
    \sin(\pi X^n_{t_k})(t-t_k)
	+B_t-B_{t_k}, \quad  t_k\leq t <t_{k+1}, \, k=0,\cdots,n-1.
    \end{align*}

In this example, the drift and its derivative are given by
\begin{align*}
V(y)=\sin(\pi y),
\qquad
V'(y)=\pi\cos(\pi y).
\end{align*}
The deterministic system $\dot y=\sin(\pi y)$ has stable equilibria
at the odd integers and unstable equilibria at the even integers.
In particular, $-1$ and $1$ are two adjacent stable equilibria,
separated by the unstable equilibrium $0$.
We consider transition paths satisfying
\begin{align*}
\phi^n_0=-1,
\qquad
\phi^n_1=1.
\end{align*}
According to Theorem \ref{main thm}, the numerical
Onsager-Machlup functional is
\begin{align*}
	L^n(\phi^n,\dot\phi^n)
	=\sum_{k=0}^{n-1}
	\int_{t_k}^{t_{k+1}}
	\left|
	\dot\phi^n_t-\sin\bigl(\pi\phi^n_{t_k}\bigr)
	\right|^2dt.
\end{align*}
Substituting
$V(y)=\sin(\pi y)$ and
$V'(y)=\pi\cos(\pi y)$ into \eqref{EL},
we obtain the following Euler-Lagrange system for $\phi^n$
\begin{align*}
	\begin{cases}
		\ddot\phi^n_t=0,
		&t\in(t_k,t_{k+1}),\\[1ex]
		\begin{aligned}
			\dot\phi^n(t_k^+)-\dot\phi^n(t_k^-)
			={}&\sin\bigl(\pi\phi^n_{t_k}\bigr)
			-\sin\bigl(\pi\phi^n_{t_{k-1}}\bigr)\\
			&-\pi\cos\bigl(\pi\phi^n_{t_k}\bigr)
			\displaystyle\int_{t_k}^{t_{k+1}}
			\left[
			\dot\phi^n_t-\sin\bigl(\pi\phi^n_{t_k}\bigr)
			\right]dt
		\end{aligned}
		&k=1,\ldots,n-1,
	\end{cases}
\end{align*}
with the boundary conditions
$\phi^n_0=-1$ and $\phi^n_1=1$.
	\begin{figure}[htbp]
		\centering
		\includegraphics[width=1.0\textwidth]{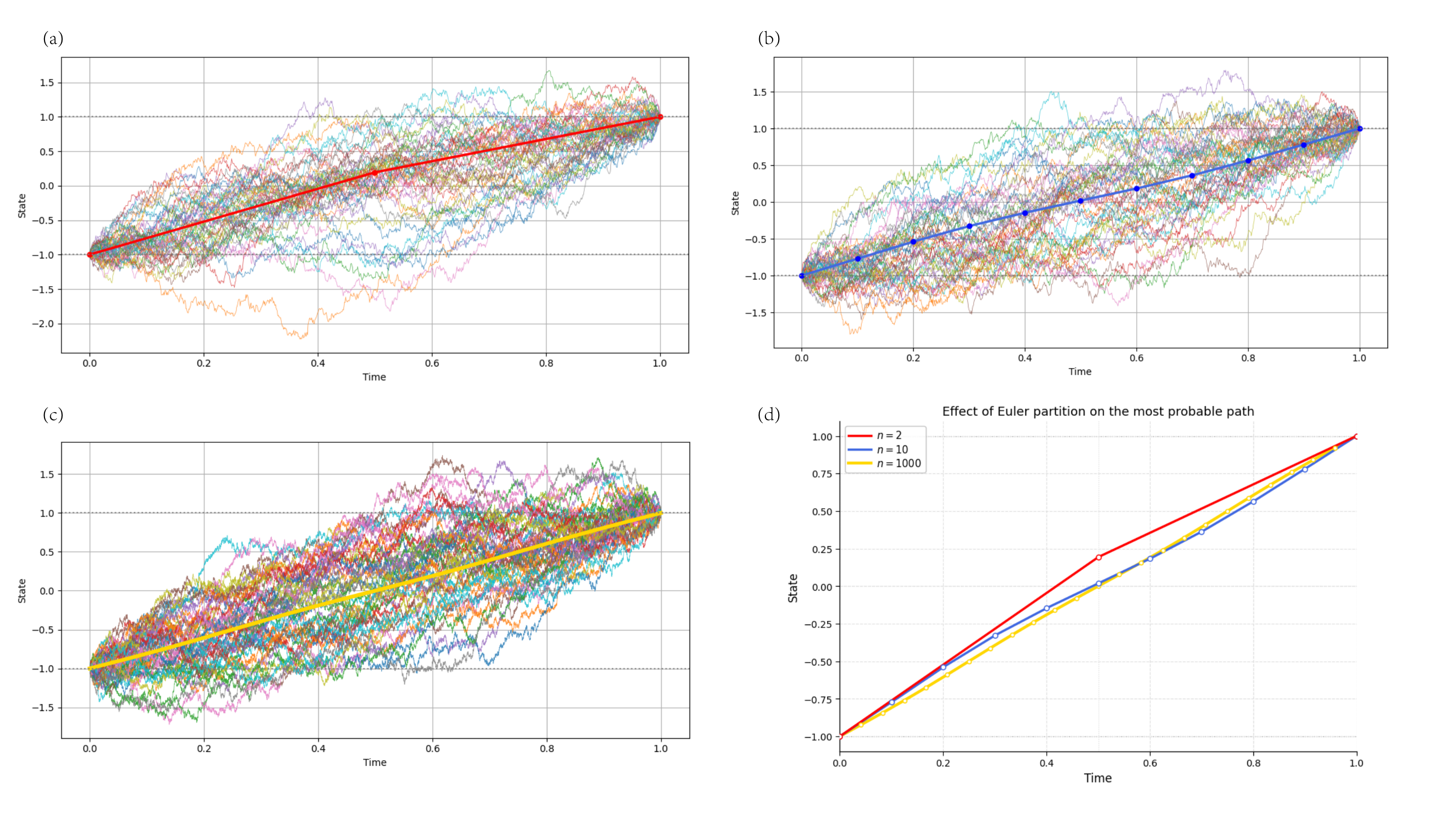}
		\caption{(a) The pattern of different sample paths and the most probable path (red polyline) when $n=2$.
			(b) The pattern of different sample paths and the most probable path (blue polyline) when $n=10$.
			(c) The pattern of different sample paths and the most probable path (yellow polyline) when $n=1000$.
			(d) The change of the most probable path for system \eqref{example} with respect to different partition $n$.}
		\label{fig}
	\end{figure}
\begin{figure}[htbp]
	\centering
	\includegraphics[width=1.0\textwidth]{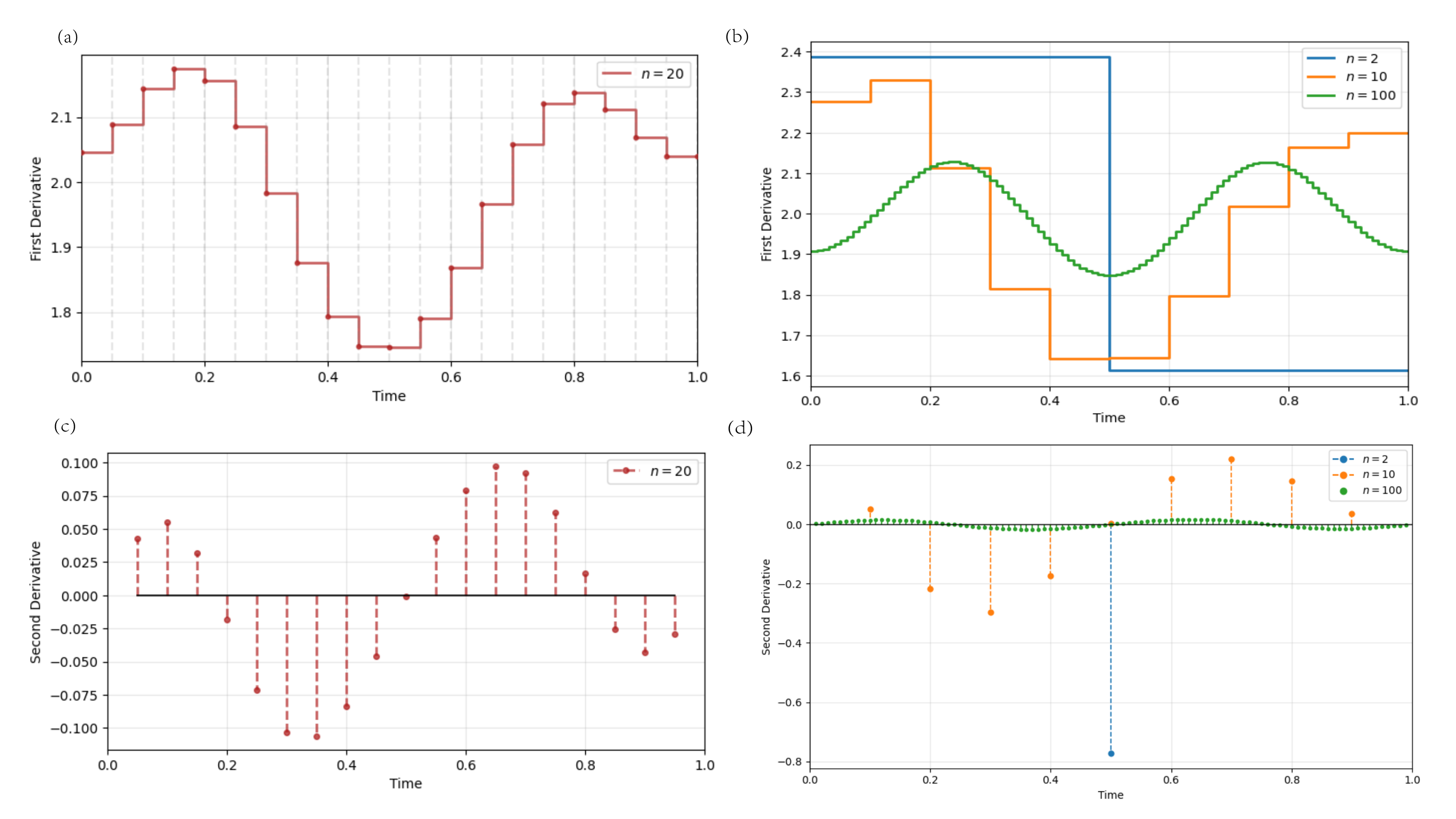}
	\caption{(a) The pattern of the piecewise constant first derivative $\dot{\phi}^n$ for $n=20$.
		(b) The comparison of the first derivative of the most probable path for $n=2$, $10$, and $100$.
		(c) The pattern of the second derivative $\ddot{\phi}^n$ for $n=20$.
		(d) The comparison of the second derivative for $n=2$, $10$, and $100$.}
	\label{fig2}
\end{figure}

Through numerical simulations, we obtain the most probable transition
paths connecting the two distinct metastable states of system
\eqref{example} for $n=2$, $10$, $1000$, and the results are shown in
Figure \ref{fig}.
Panels \ref{fig}(a)-(c) show the conditioned sample paths together with the
corresponding most probable paths for $n=2$, $10$ and $1000$, respectively. 
The most probable paths are plotted as red, blue, and yellow polylines, respectively. 
Panel \ref{fig}(d) compares the most probable paths 
obtained with different numbers of subintervals. 
In each case, adjacent Euler nodes are connected by an affine line segment.

In addition, Figure \ref{fig2} illustrates the first derivative and the
distributional second derivative of the most probable transition paths.
Panel \ref{fig2}(a) displays the piecewise constant first derivative
$\dot{\phi}^n$ for $n=20$. 
On each open subinterval $(t_k,t_{k+1})$, the path is affine and therefore
$\ddot{\phi}^{20}=0$, while $\dot{\phi}^{20}$ remains constant. 
At the partition points, the one-sided derivatives may differ.
Panel \ref{fig2}(b) compares the piecewise constant first derivatives for
$n=2$, $10$, $100$. 
As the mesh is refined, the staircase functions
provide increasingly accurate approximations to the limiting smooth
velocity profile.
Panel \ref{fig2}(c) shows the distributional second derivative for $n=20$.
Since $\dot{\phi}^n$ is piecewise constant, its classical derivative
vanishes on every open subinterval. Its distributional derivative is
concentrated at the partition points and is given by
\begin{align*}
\ddot{\phi}^n=
\sum_{k=1}^{n-1}\left(
\dot{\phi}^n(t_k^+)-\dot{\phi}^n(t_k^-)
\right)\delta_{t_k}.
\end{align*}
Thus, the impulses in panel \ref{fig2}(c) have amplitudes equal to the jump
discontinuities of $\dot{\phi}^n$.
Panel \ref{fig2}(d) compares these jump amplitudes for $n=2$, $10$, $100$.
As the partition is refined, the number of impulses increases, while
their typical amplitudes decrease. Consequently, the discrete impulse
representation becomes denser and approaches the corresponding
continuous limiting behavior.

Finally, let $\psi$ minimize $\mathcal F$ in \eqref{eq:euler-actions}
and let $\varphi$ be the most probable path of the original SDE
from $-1$ to $1$. By the classical Onsager--Machlup theory, $\varphi$ minimizes
\begin{align*}
    \mathcal F_{\mathrm{OM}}(\phi)
    =\mathcal F(\phi)+\pi\int_0^1\cos(\pi\phi_t)\,dt,
    \qquad \phi\in\mathcal A_{-1,1}.
\end{align*}
For $\phi\in\mathcal A_{-1,1}$, we have
$\int_0^1\dot\phi_t V(\phi_t)\,dt=\int_{-1}^1 V(y)\,dy=0$.
Hence $\mathcal F$ and $\mathcal F_{\mathrm{OM}}$ take the form
\begin{align*}
    \int_0^1\big(|\dot\phi_t|^2+U(\phi_t)\big)\,dt,\qquad
    U(y)=\begin{cases}
        \sin^2(\pi y),&\text{for }\mathcal F,\\
        \sin^2(\pi y)+\pi\cos(\pi y),&\text{for }\mathcal F_{\mathrm{OM}}.
    \end{cases}
\end{align*}

\begin{figure}[htbp]
    \centering
    \includegraphics[width=1.0\textwidth]{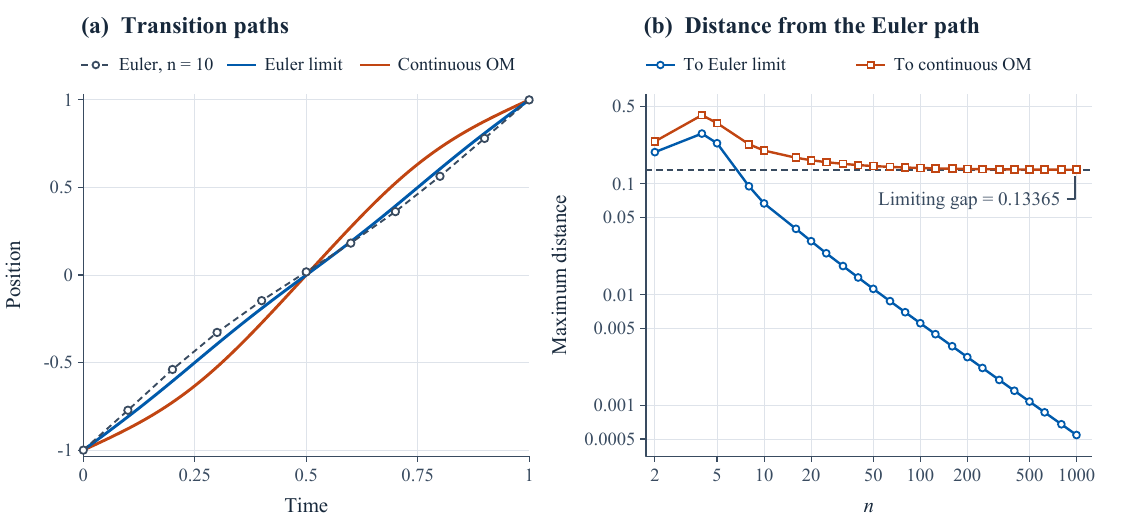}
    \caption{(a) The Euler path $\phi^{10}$, the limiting path $\psi$ and
    the continuous OM path $\varphi$.
    (b) The uniform distances from $\phi^n$ to $\psi$ and $\varphi$
    for $24$ meshes with $2\leq n\leq1000$. The dashed line marks
    $\|\psi-\varphi\|_\infty\approx0.133646$.}
    \label{fig:euler-sine-comparison}
\end{figure}

Figure~\ref{fig:euler-sine-comparison}(a) compares the three transition
paths for $n=10$. In panel~\ref{fig:euler-sine-comparison}(b),
$\|\phi^n-\psi\|_\infty$ decreases as $n$ increases from $10$ to $1000$,
while $\|\phi^n-\varphi\|_\infty$ approaches $\|\psi-\varphi\|_\infty$.
For $n=1000$, we obtain
\begin{align*}
    \|\phi^{1000}-\psi\|_\infty\approx0.000544,\qquad
    \|\phi^{1000}-\varphi\|_\infty\approx0.134185.
\end{align*}

	\end{example}
\newpage

	\section*{Statements and declarations}
	\textbf{Competing interests.} The authors declare that they have no competing interests.

	\textbf{Use of generative artificial intelligence.}
	OpenAI ChatGPT and Codex were used to assist with proof auditing,
	numerical implementation, and manuscript preparation.
	The authors take full responsibility for the mathematical content.

	{\bf Acknowledgement}   H. Gao was supported in part by the NSFC Grant Nos. 12571164, the Jiangsu Provincial Scientific Research Center of Applied Mathematics under Grant No. BK20233002 and  the fundamental Research
	Funds for the Central Universities No. RF1028623037.  S. Liu  and J. Duan were supported by the National Natural Science Foundation of China (Grant
	No. 12141107), the Guangdong Provincial Key Laboratory of Mathematical and Neural Dynamical
	Systems (Grant No. 2024B1212010004), the CrossDisciplinary ResearchTeam on Data Science and
	Intelligent Medicine (Grant No. 2023KCXTD054), and the Guangdong-Dongguan Joint Research
	(Grant No. 2023A151514 0016). S. Liu was also supported by the Guangdong-Dongguan Joint Research (Grant No.
	2024A1515110213), the China Postdoctoral Science Foundation under (Grant No. 2025M783080) and the Dongguan Basic Research Fund (Grant No. 20251800400262).

	
	\bibliographystyle{amsplain}
	
	\bibliography{ref2}
	
\end{document}